\documentclass{amsart}

\usepackage[T1]{fontenc}
\usepackage[utf8]{inputenc}
\usepackage{lmodern}
\usepackage{amsmath,amssymb,amsthm,mathtools}
\usepackage{enumitem}
\usepackage{xurl}
\usepackage[dvipsnames]{xcolor}
\usepackage[colorlinks=true,linkcolor=MidnightBlue,citecolor=MidnightBlue,urlcolor=MidnightBlue]{hyperref}
\usepackage[capitalize,nameinlink]{cleveref}

\setlist{leftmargin=2em,itemsep=2pt,topsep=4pt}

\newtheorem{theorem}{Theorem}[section]
\newtheorem{lemma}[theorem]{Lemma}
\newtheorem{proposition}[theorem]{Proposition}

\newtheorem{introthm}{Theorem}

\theoremstyle{definition}
\newtheorem*{example}{Example}
\theoremstyle{remark}
\newtheorem*{remark}{Remark}

\newcommand{\R}{\mathbb R}
\newcommand{\C}{\mathbb C}
\newcommand{\Z}{\mathbb Z}
\newcommand{\Sym}{\Sigma}
\newcommand{\Conf}{F}
\newcommand{\genus}{\operatorname{g}}
\newcommand{\secat}{\operatorname{secat}}
\newcommand{\tr}{\operatorname{tr}}
\newcommand{\res}{\operatorname{res}}
\newcommand{\abs}[1]{\lvert #1\rvert}

\begin{document}

\title[The Schwarz genus of configuration spaces]{The Vassiliev--Karasev lower bound for the Schwarz genus of configuration spaces is sharp}

\author{Neria Baris}
\address{Mathematical Institute, University of Oxford, Andrew Wiles Building, Woodstock Road, Oxford OX2 6GG, United Kingdom}
\email{neria.baris@gmail.com}


\begin{abstract}
We compute the Schwarz genus of the covering of unordered by ordered configurations of $m$ distinct points in $\R^D$. For all $m\ge2$ and $D\ge2$ it equals $(D-1)\max_p(m-s_p(m))+1$, where $s_p(m)$ is the sum of the base-$p$ digits of $m$. Hence (i) the lower bound of Vassiliev and Karasev is always sharp, (ii) the genus is determined by the cohomology of Sylow subgroups, one prime at a time, and (iii) it reaches its largest possible value $(D-1)(m-1)+1$ exactly when $m$ is a prime power.

In the plane the genus bounds from below the topological complexity of finding the roots of a polynomial of degree $m$. For example $g(15,2)=13$, so every root-finding algorithm for degree $15$ needs at least $12$ branchings. For odd primes $p$ we get $g(2p^k,2)=2p^k-1$, and in particular $g(18,2)=17$. This disproves Arone's conjecture that the genus in the plane is maximal whenever the homology group $H_{m-1}(\Sigma_m;L_m)$ is non-zero; what decides whether the genus is maximal is whether a homomorphism into this group vanishes.

The main tool is a Sylow principle in the stable range, which extends an argument of Crabb from spheres to arbitrary targets. For a finite reflection group $W$ of rank $n$ acting essentially on $V$, the genus of the complement of its arrangement in $V\otimes\R^D$ is maximal, equal to $(D-1)n+1$, if and only if some Sylow subgroup fixes no non-zero vector. Equivalently, the indices of the maximal parabolic subgroups have a common factor. Among irreducible groups only type $A_{m-1}$ with $m$ not a prime power falls short of the maximum.

An appendix gives a consequence for machine learning. The least size of a continuous weighted frame for networks that are invariant under reordering $n$ points in $\R^d$ lies between the largest prime $p\le n$ and the genus, and in the plane this determines it for many $n$. We also construct an explicit frame of size $(d-1)(n-1)+1$.
\end{abstract}

\maketitle

\section{Introduction}

We show that the Schwarz genus of the covering of unordered by ordered configurations of $m$ points in $\R^D$ equals $(D-1)\max_p(m-s_p(m))+1$ for all $m\ge2$ and $D\ge2$, where $s_p(m)$ is the sum of the base-$p$ digits of $m$. This is the lower bound of Vassiliev in the plane and of Karasev in higher dimensions. In the plane the genus minus one bounds from below the number of branchings of any algorithm that finds the roots of a polynomial of degree $m$, so the result gives the exact value of this bound in every degree. The genus is detected by the cohomology of the Sylow subgroups, one prime at a time.

Let $\Conf(\R^D,m)$ be the space of ordered $m$-tuples of pairwise distinct points of $\R^D$. The symmetric group $\Sym_m$ acts on it freely by permuting the points. A section of the quotient map over a subset of $\Conf(\R^D,m)/\Sym_m$ is a continuous rule that numbers the points of each configuration in the subset. For $D\ge2$ no such rule exists on the whole quotient, and the least number of open sets that cover the quotient and carry such rules is the Schwarz genus~\cite{Schwarz66}
\[
g(m,D)=\genus\bigl(\Conf(\R^D,m)\to\Conf(\R^D,m)/\Sym_m\bigr)
\]
We use the unreduced convention, in which a covering with a global section has genus $1$. The sectional category used by many authors is $\secat=\genus-1$.

For $D=2$ the quotient is the space of monic complex polynomials of degree $m$ with distinct roots, and the covering is given by the orderings of the roots. Smale~\cite{Smale87} related this covering to the complexity of root-finding. An algorithm with $k$ branchings divides the space of polynomials into $k+1$ pieces and numbers the roots continuously on each piece, so $k\ge g(m,2)-1$.

Put
\[
M(m)=\max_p\bigl(m-s_p(m)\bigr)
\]
the maximum over all primes. Vassiliev~\cite{Vassiliev88,Vassiliev92} proved that $g(m,2)\ge M(m)+1$, and Karasev~\cite[Thm.~9]{Karasev09} proved that $g(m,D)\ge(D-1)M(m)+1$ for all $D$. The base of the covering has a model of dimension $N=(D-1)(m-1)$, so $g(m,D)\le N+1$. When $m$ is a prime power the two bounds agree. De Concini, Procesi and Salvetti~\cite{DPS04} showed that $g(6,2)=5$. Arone~\cite{Arone06} and Roth~\cite{Roth08} studied further values. Chen and Gu~\cite{ChenGu} note that the genus is unknown for infinitely many $m$.

\begin{introthm}\label{thm:A}
For all $m\ge2$ and $D\ge2$,
\[
g(m,D)=(D-1)\max_p\bigl(m-s_p(m)\bigr)+1
\]
\end{introthm}

The difference between the dimension bound $N+1$ and the genus is $(D-1)\bigl(\min_ps_p(m)-1\bigr)$, so the genus is maximal exactly when $m$ is a prime power. For $m=2p^k$ with $p$ an odd prime, the digit sum in base $p$ is $2$, and the theorem gives $g(2p^k,2)=2p^k-1$.

De Concini, Procesi and Salvetti~\cite{DPS04} showed, in the form stated by Arone~\cite[Thm.~1.2]{Arone06}, that $g(m,2)<m$ if and only if a certain homomorphism
\[
H_{m-1}(\mathrm{Br}_m;L_m)\to H_{m-1}(\Sym_m;L_m)
\]
is zero, where $\mathrm{Br}_m$ is the braid group and $L_m$ is the top cohomology of $\Conf(\C,m)$. In 2006 Arone~\cite{Arone06} showed that the target group vanishes unless $m$ is a prime power or twice a prime power, and also for $m=2p$. He found that it does not vanish for $m=18$~\cite[Thm.~1.5(2)]{Arone06}, and he conjectured~\cite[Conj.~1.6]{Arone06} that $g(m,2)=m$ whenever it does not vanish. \Cref{thm:A} gives $g(18,2)=17$, which disproves the conjecture.\footnote{For $m=18$ the argument is short. Here $N=L=17$, so only the primary obstruction, in degree $17$, can be non-zero. A Sylow $2$-subgroup preserves a block of $16$ points and a block of $2$ points, and a Sylow $3$-subgroup preserves two blocks of $9$ points. In both cases the forgetful map lands in a free complex of dimension $16$, so the obstruction vanishes on these subgroups. The primes $5$, $7$, $11$, $13$ and $17$ are handled in the same way, with $6$, $6$, $8$, $6$ and $2$ blocks. The indices of the seven Sylow subgroups have no common prime factor, so the transfer shows that the obstruction vanishes, and $g(18,2)\le17$. Vassiliev's bound for $p=3$ gives equality.} For $m=18$ the homomorphism is therefore zero although its target is not. The case $2p^k$ with $k\ge2$ had been described as open by Roth~\cite{Roth08} and by Moroni, Salvetti and Villa~\cite{MSV14}. The new values in the plane for $m\le40$ are $g(15,2)=13$, $g(21,2)=19$, $g(35,2)=33$ and $g(39,2)=37$, and \cref{tab:values} lists all non-prime-powers up to $40$.

The upper bound in \cref{thm:A} rests on the following principle.

\begin{introthm}\label{thm:S}
Let $G$ be a finite group, $X$ a finite free $G$-CW complex of dimension $n$, and $Z$ a $G$-CW complex that is $c$-connected, where $c\ge1$ and $n\le2c+1$. If for every prime $p$ there is a map $X\to Z$ that is equivariant for a Sylow $p$-subgroup of $G$, then there is a $G$-equivariant map $X\to Z$.
\end{introthm}

When $Z$ is the sphere of a representation, \cref{thm:S} is due to Crabb~\cite[Prop.~4.1, Prop.~4.2, Cor.~4.8--4.10]{Crabb22}, who calls the argument standard and refers to Crabb and James~\cite[Lemma~12.45]{CrabbJames98} and to~\cite[Prop.~6.5]{Crabb12}. The proof given here follows his and works for any highly connected target. The case $n=c+2$, in which only the primary obstruction appears, is the classical lemma of \"Ozaydin~\cite{Ozaydin87}, and it suffices in the plane whenever some digit sum of $m$ equals $2$.

\subsection*{The idea of the proof}
By a classical description of the genus, $g(m,D)\le L$ holds exactly when the configuration space maps equivariantly to the join of $L$ copies of $\Sym_m$. A Sylow $p$-subgroup of $\Sym_m$ preserves a partition of the points into $s_p(m)$ blocks whose sizes are the powers of $p$ in the base-$p$ expansion of $m$. Forgetting that points in different blocks are distinct gives an equivariant map to a product of smaller configuration spaces, which has a free model of dimension $(D-1)(m-s_p(m))$. So every Sylow subgroup admits an equivariant map into the join of $L=(D-1)M(m)+1$ copies of $\Sym_m$. This join is $(L-2)$-connected, the configuration space has a model of dimension $N\le2(L-2)+1$, and \cref{thm:S} gives the global map. Its proof shows that in this range the map exists if and only if a single element of a group of stable equivariant maps vanishes, and a transfer argument shows that this element vanishes when it vanishes on every Sylow subgroup.

\subsection*{Reflection groups}
The symmetric group is the reflection group of type $A$, and the method applies to every finite reflection group. Let $W$ be a finite real reflection group acting essentially on $V=\R^n$, with reflecting hyperplanes $\mathcal A$, and for $D\ge2$ let
\[
M_W^{(D)}=V\otimes\R^D\setminus\bigcup_{H\in\mathcal A}H\otimes\R^D
\]
The group $W$ acts freely on $M_W^{(D)}$. For $D=2$ this is the complement of the complexified arrangement, and for $W=\Sym_m$ it is $\Conf(\R^D,m)$ up to a contractible factor. Let $g_W(D)$ be the genus of $M_W^{(D)}\to M_W^{(D)}/W$, and put $N_W=(D-1)n$. Let $d_W$ be the greatest common divisor of the indices of the maximal standard parabolic subgroups of $W$, and for a prime $p$ let $c_p=\operatorname{codim}V^{P_p}$, where $P_p$ is a Sylow $p$-subgroup.

\begin{introthm}\label{thm:C}
Let $W$ be a finite essential reflection group of rank $n$ and let $D\ge2$.
\begin{enumerate}[label=\textup{(\roman*)}]
\item $(D-1)\max_pc_p+1\le g_W(D)\le N_W+1$, and the genus of the restriction to a Sylow $p$-subgroup is exactly $(D-1)c_p+1$.
\item $g_W(D)=N_W+1$ if and only if $d_W>1$, and this happens if and only if some Sylow subgroup of $W$ fixes no non-zero vector of $V$.
\item If $W$ is irreducible, then $g_W(D)=N_W+1$ if and only if $W$ is not of type $A_{m-1}$ with $m$ not a prime power.
\item If $2\max_pc_p\ge n+1$, then $g_W(D)=(D-1)\max_pc_p+1$. This holds for every irreducible $W$, and for every reducible $W$ except the products of dihedral groups $I_2(k_i)$ with all $k_i$ odd \textup{(}here $A_2=I_2(3)$\textup{)} in which no prime divides more than half of the $k_i$.
\end{enumerate}
\end{introthm}

For $D=2$ and irreducible $W$, part (iii) is due to De Concini and Salvetti~\cite[Thm.~4.2.1]{DS00}. Parts (i), (ii) and (iv), and part (iii) for $D\ge3$, are new. The incidence numbers of De Concini and Salvetti show that the top twisted cohomology of $M_W^{(D)}/W$ is cyclic of order $d_W$, and we show that it is generated by an Euler class (\cref{prop:top}). The smallest group not covered by (ii) and (iv) is $A_2\times I_2(5)$, for which $2D-1\le g\le4D-4$.

\section{Preliminaries}\label{sec:prelim}

\subsection{The genus}
Let $E\to B$ be a principal bundle with finite structure group $\Gamma$ over a paracompact space. We use the following facts~\cite{Schwarz66}.

\begin{enumerate}[label=(G\arabic*)]
\item\label{G:join} $\genus(E)\le r$ if and only if there is a $\Gamma$-equivariant map $E\to\Gamma^{*r}$ into the join of $r$ copies of the discrete space $\Gamma$.
\item\label{G:dim} If $B$ is a CW complex of dimension $N$, then $\genus(E)\le N+1$.
\item\label{G:pull} $\genus(f^*E)\le\genus(E)$ for every map $f\colon B'\to B$. In particular the genus depends only on the equivariant homotopy type of $E$.
\item\label{G:sub} If $K\subset\Gamma$ is a subgroup, then the genus of $E\to E/K$ is at most $\genus(E)$.
\item\label{G:coh} If $\genus(E)\le r$, then every class in $H^k(B\Gamma;A)$ with $k\ge r$, for any local coefficients $A$, pulls back to zero in $H^k(B;A)$.
\end{enumerate}

The join $\Gamma^{*r}$ is a free $\Gamma$-CW complex of dimension $r-1$, and it is $(r-2)$-connected, as is every join of $r$ non-empty discrete spaces. Every free $\Gamma$-CW complex of dimension at most $\ell$ maps equivariantly to every $(\ell-1)$-connected $\Gamma$-space~\cite[Ch.~II]{tomDieck87}. With \ref{G:join} this gives \ref{G:dim}. It also gives \ref{G:sub}, because $\Gamma^{*r}$ is a free $K$-complex of dimension $r-1$ and therefore maps $K$-equivariantly to $K^{*r}$. Fact \ref{G:coh} holds because, by \ref{G:join}, the classifying map $B\to B\Gamma$ then factors through $\Gamma^{*r}/\Gamma$, a complex of dimension $r-1$.

\subsection{Models and the lower bound}
Blagojevi\'c and Ziegler~\cite[Thm.~3.13]{BZ14} construct a finite free regular $\Sym_m$-CW complex $\mathcal F(D,m)$ of dimension $(D-1)(m-1)$, which is a $\Sym_m$-equivariant strong deformation retract of $\Conf(\R^D,m)$. For $m=1$ it is a point. Karasev~\cite[Thm.~9]{Karasev09} proved that
\[
g(m,D)\ge(D-1)\bigl(m-s_p(m)\bigr)+1
\]
for every prime $p$, in the unreduced convention used here. For $D=2$ this is Vassiliev's bound. When $m$ is a power of $p$, the right-hand side is $N+1$.

\subsection{Stable maps out of free complexes}
Let $G$ be a finite group, $X$ a free $G$-CW complex and $Y$ a based $G$-CW complex. We write
\[
\{X_+,Y\}^G=\operatorname*{colim}_k\,[\Sigma^kX_+,\Sigma^kY]^G_*
\]
for the group of stable $G$-maps, where $\Sigma^k$ is the suspension by a sphere with trivial action. Because $X$ is free, this group agrees with the group of maps in the genuine equivariant stable category, in which one suspends by all representation spheres~\cite[Ch.~II]{LMS86}. It is contravariant in $X$, and a cofibre sequence in $Y$ gives an exact sequence of these groups. For a subgroup $K\subset G$ there is a restriction $\res^G_K\colon\{X_+,Y\}^G\to\{X_+,Y\}^K$.

The group $R=\{X_+,S^0\}^G$ is a ring. Since $X$ is free and $S^0$ has the trivial action, $R$ is the stable cohomotopy ring $\omega^0(B_+)$ of $B=X/G$. It acts on $\{X_+,Y\}^G$ through the diagonal of $X$, by $a\cdot x=(a\wedge x)\circ\Delta$.

\section{A Sylow principle in the stable range}\label{sec:sylow}

In this section $G$, $X$, $Z$, $n$ and $c$ are as in \cref{thm:S}.

\subsection{The obstruction element}
Let $c_Z\colon Z_+\to S^0$ collapse $Z$ to the non-base point. Its mapping cone is the unreduced suspension $SZ$, based at one cone point, and the non-base point of $S^0$ goes to the other cone point. Let $\ast$ be the base point of $SZ$ and $\sigma$ the other cone point. Both are fixed by $G$. The cofibre sequence
\[
Z_+\xrightarrow{\;c_Z\;}S^0\xrightarrow{\;j\;}SZ
\]
gives an exact sequence
\[
\{X_+,Z_+\}^G\longrightarrow\{X_+,S^0\}^G\longrightarrow\{X_+,SZ\}^G
\]
Let $1\in\{X_+,S^0\}^G$ be the class of the collapse $c_X$, and define
\[
\theta_G(X,Z)=j_*(1)\in\{X_+,SZ\}^G
\]
Unstably, $\theta_G$ is represented by the constant map $X\to SZ$ with value $\sigma$. No choices enter the definition, so restriction to a subgroup $K$ gives
\begin{equation}\label{eq:nat}
\res^G_K\,\theta_G(X,Z)=\theta_K(X,Z)
\end{equation}
If $h\colon X\to Z$ is a $G$-map, then $c_Z\circ h_+=c_X$, and exactness gives $\theta_G(X,Z)=0$.

\subsection{Desuspension}
\begin{lemma}\label{lem:desusp}
If $\theta_G(X,Z)=0$, then there is a $G$-map $X\to Z$.
\end{lemma}

\begin{proof}
We use the equivariant Whitehead theorem for free complexes~\cite[Ch.~II]{tomDieck87}. If $f\colon U\to V$ is a $G$-map that is $k$-connected as a map of spaces and $X$ is a free $G$-CW complex, then $f_*\colon[X,U]^G\to[X,V]^G$ is surjective when $\dim X\le k$ and injective when $\dim X\le k-1$. The same holds for based maps out of $X_+$.

The space $SZ$ is $(c+1)$-connected. For a $(c+1+k)$-connected space $T$, the Freudenthal map $T\to\Omega\Sigma T$ is $(2c+3+2k)$-connected. Since $n\le2c+1$, each stabilisation map $[\Sigma^kX_+,\Sigma^kSZ]^G_*\to[\Sigma^{k+1}X_+,\Sigma^{k+1}SZ]^G_*$ is injective, and so is the map from unstable to stable classes. Therefore the constant map at $\sigma$ is $G$-homotopic, as a based map $X_+\to SZ$, to the constant map at $\ast$.

Such a homotopy is a $G$-map from $X$ to the space $\mathcal P$ of paths in $SZ$ from $\sigma$ to $\nu$, on which $G$ acts pointwise. The meridian map $\mu\colon Z\to\mathcal P$, which sends $z$ to the path through $z$, is a $G$-map. After forgetting the action, $\mathcal P$ is homotopy equivalent to $\Omega\Sigma Z$ and $\mu$ becomes the Freudenthal map, which is $(2c+1)$-connected because $Z$ is $c$-connected. Since $n\le2c+1$, the $G$-map $X\to\mathcal P$ is $G$-homotopic to $\mu\circ h$ for a $G$-map $h\colon X\to Z$.
\end{proof}

\subsection{Transfer}
Let $K\subset G$ be a subgroup. The $G$-map $\pi\colon G/K\times X\to X$ is a finite covering, and the map $[g,x]\mapsto(gK,gx)$ identifies $G_+\wedge_KX_+$ with $(G/K\times X)_+$. Hence
\[
\{X_+,Y\}^K\cong\{(G/K\times X)_+,Y\}^G
\]
and under this identification $\res^G_K(x)=x\circ\pi_+$. Embed $G/K$ in a representation $V$ of $G$, and let $t_K\colon S^0\to(G/K)_+$ be the equivariant Pontryagin--Thom map of this embedding. It is a stable $G$-map, and $t_K\wedge\mathrm{id}_{X_+}$ is the transfer of the covering $\pi$. Over $B$ it is the transfer of Becker and Gottlieb~\cite{BeckerGottlieb75} of the finite covering $X/K\to X/G$. Define
\[
\tr^K_G\colon\{X_+,Y\}^K\to\{X_+,Y\}^G,\qquad\tr^K_G(y)=y\circ(t_K\wedge\mathrm{id}_{X_+})
\]
The composite $c_{G/K}\circ t_K\in\{S^0,S^0\}^G$ is the class $[G/K]$ of the Burnside ring. Let $u_K\in R$ be its image under $c_X$. Then for every $x\in\{X_+,Y\}^G$,
\begin{equation}\label{eq:proj}
\tr^K_G\res^G_K(x)=x\circ\bigl([G/K]\wedge\mathrm{id}_{X_+}\bigr)=u_K\cdot x
\end{equation}
The second equality holds because $(c_X\wedge\mathrm{id})\circ\Delta=\mathrm{id}$. The class $u_K$ restricts at each point of $B$ to the underlying degree of $[G/K]$, which is $[G:K]$.

\begin{lemma}\label{lem:nilp}
Let $I\subset R=\omega^0(B_+)$ be the ideal of classes that restrict to zero at every point of $B$. If $\dim B=n$, then $I^{n+1}=0$.
\end{lemma}

\begin{proof}
Let $F^j\subset R$ be the kernel of restriction to the $(j-1)$-skeleton of $B$. Then $I\subset F^1$, because the $0$-skeleton is a discrete set of points, and $F^{n+1}=0$. If $a\in F^i$ and $b\in F^j$, then $a$ and $b$ lift to $\omega^0(B,B^{(i-1)})$ and $\omega^0(B,B^{(j-1)})$, so $a\times b$ lifts to $\omega^0\bigl(B\times B,\,B^{(i-1)}\times B\cup B\times B^{(j-1)}\bigr)$. A cellular approximation of the diagonal maps $B^{(i+j-1)}$ into $B^{(i-1)}\times B\cup B\times B^{(j-1)}$, so $ab=\Delta^*(a\times b)$ vanishes on $B^{(i+j-1)}$, and $F^iF^j\subset F^{i+j}$. Hence $I^{n+1}\subset F^{n+1}=0$.
\end{proof}

\begin{proof}[Proof of \cref{thm:S}]
For each prime $p$ dividing $\abs{G}$ let $P_p$ be a Sylow $p$-subgroup that admits a $P_p$-map $X\to Z$. Then $\theta_{P_p}(X,Z)=0$, and by \eqref{eq:nat} and \eqref{eq:proj}
\[
u_{P_p}\cdot\theta_G(X,Z)=\tr\res\,\theta_G(X,Z)=\tr\,\theta_{P_p}(X,Z)=0
\]
The indices $[G:P_p]$ have no common prime factor, because $[G:P_p]$ is prime to $p$ and every prime dividing all of them divides $\abs G$. Choose integers $a_p$ with $\sum_pa_p[G:P_p]=1$, and put $u=\sum_pa_pu_{P_p}$. At every point of $B$ the class $u$ restricts to $1$, so $u=1+x$ with $x\in I$. By \cref{lem:nilp}, $x$ is nilpotent, and $u$ is a unit of $R$. Since $u\cdot\theta_G(X,Z)=0$ and the action of $R$ is unital and associative, we get $\theta_G(X,Z)=0$, and \cref{lem:desusp} gives a $G$-map $X\to Z$.
\end{proof}

\begin{remark}\label{rem:range}
The range condition cannot be dropped. The examples in~\cite[Prop.~2.20 and Prop.~3.4]{Crabb22} are free complexes that map to a representation sphere equivariantly for every Sylow subgroup but not for the whole group. In these examples the dimension of the complex is well above twice the connectivity of the sphere.
\end{remark}

\section{Proof of \texorpdfstring{\cref{thm:A}}{Theorem A}}\label{sec:proof}

\begin{lemma}\label{lem:range}
For every $m\ge2$ we have $2M(m)\ge m$.
\end{lemma}

\begin{proof}
For $m=2,3,4$ the values of $M(m)$ are $1,2,3$, attained at the primes $2,3,2$. For $m\ge5$ we use $M(m)\ge m-s_2(m)$. The number of binary digits of $m$ is $\lfloor\log_2m\rfloor+1$, so $s_2(m)\le\lfloor\log_2m\rfloor+1$, and this is at most $m/2$ for $m\ge8$. For $m=5,6,7$ we have $s_2(m)=2,2,3\le m/2$.
\end{proof}

\begin{proof}[Proof of \cref{thm:A}]
Put $L=(D-1)M(m)+1$. Karasev's bound gives $g(m,D)\ge L$. If $m$ is a power of a prime $p$, then $s_p(m)=1$, so $L=N+1$, and \ref{G:dim} gives equality. Assume from now on that $m$ is not a prime power. Then $m\ge6$, so $M(m)\ge3$ by \cref{lem:range}, and $L\ge4$.

Let $X=\mathcal F(D,m)$ be the model and $Z=\Sym_m^{*L}$ the join of $L$ copies of $\Sym_m$. By \ref{G:pull}, applied to the inclusion of $X$ in the configuration space and to the retraction onto $X$, the covering and its restriction to $X$ have the same genus. By \ref{G:join} it suffices to find a $\Sym_m$-map $X\to Z$.

The join $Z$ is $c$-connected with $c=L-2\ge2$, and $\dim X=N$. The condition $N\le2c+1$ reads $(D-1)(m-1)\le2(D-1)M(m)-1$, which is equivalent to $(D-1)\bigl(2M(m)-m+1\bigr)\ge1$, and this holds by \cref{lem:range}. By \cref{thm:S} it suffices to find, for every prime $p\le m$, a map $X\to Z$ that is equivariant for a Sylow $p$-subgroup. Primes larger than $m$ have trivial Sylow subgroups.

Fix a prime $p\le m$ and write $m=\sum_ec_ep^e$ with $0\le c_e<p$, so that $r=s_p(m)=\sum_ec_e$. Partition $\{1,\dots,m\}$ into blocks $B_1,\dots,B_r$, of which $c_e$ have $p^e$ elements, and let $P$ be the product of Sylow $p$-subgroups of the symmetric groups of the blocks. By Legendre's formula the exponent of $p$ in $n!$ is $(n-s_p(n))/(p-1)$. The order of $P$ therefore has exponent $\sum_ec_e(p^e-1)/(p-1)=(m-s_p(m))/(p-1)$, so $P$ is a Sylow $p$-subgroup of $\Sym_m$, as in Kaloujnine's description~\cite{Kaloujnine48}.

Forgetting that points in different blocks are distinct gives a $P$-equivariant map
\[
\Conf(\R^D,m)\longrightarrow\prod_{b=1}^r\Conf(\R^D,B_b)
\]
We compose it with the inclusion of $X$ and with the product of the retractions of the factors onto their models. The result is a $P$-map from $X$ to $Y=\prod_b\mathcal F(D,\abs{B_b})$. With the product cell structure, $Y$ is a free $P$-CW complex of dimension
\[
\sum_{b=1}^r(D-1)\bigl(\abs{B_b}-1\bigr)=(D-1)\bigl(m-s_p(m)\bigr)\le(D-1)M(m)=L-1
\]
Since $Z$ is $(L-2)$-connected, there is a $P$-map $Y\to Z$, and composing gives a $P$-map $X\to Z$. This holds for every prime, so \cref{thm:S} gives a $\Sym_m$-map $X\to Z$, and $g(m,D)\le L$.
\end{proof}

\begin{example}\label{ex:15}
Let $m=15$ and $D=2$, so $N=14$. The digit sums of $15$ in the bases $2,3,5,7,11,13$ are $4,3,3,3,5,3$, so $M(15)=12$ and $L=13$. A Sylow $2$-subgroup preserves blocks of $8$, $4$, $2$ and $1$ points, and the product of their models has dimension $11$. For the primes $3$, $5$, $7$ and $13$ the blocks have sizes $9,3,3$ and $5,5,5$ and $7,7,1$ and $13,1,1$, and the products have dimension $12$. For $p=11$ the dimension is $10$. In every case the dimension is at most $L-1=12$, so every Sylow subgroup maps equivariantly into the $11$-connected join $\Sym_{15}^{*13}$. The model has dimension $14\le23$, so \cref{thm:S} applies, and $g(15,2)=13$. \"Ozaydin's lemma alone gives only $g(15,2)\le14$, because it handles a single obstruction, while here the target has dimension $12$ and there are obstructions in two degrees.
\end{example}

\begin{table}[ht]
\caption{The genus $g(m,2)$ for $m\le40$ not a prime power. For prime powers $g(m,2)=m$.}\label{tab:values}
\centering
\small
\begin{tabular}{c|cccccccccc}
$m$ & 6 & 10 & 12 & 14 & 15 & 18 & 20 & 21 & 22 & 24\\
$g(m,2)$ & 5 & 9 & 11 & 13 & 13 & 17 & 19 & 19 & 21 & 23\\
\hline
$m$ & 26 & 28 & 30 & 33 & 34 & 35 & 36 & 38 & 39 & 40\\
$g(m,2)$ & 25 & 27 & 29 & 32 & 33 & 33 & 35 & 37 & 37 & 39
\end{tabular}
\end{table}

\section{Reflection groups}\label{sec:coxeter}

In this section $W$ is a finite real reflection group acting essentially on $V=\R^n$, with simple reflections $S$ and reflecting hyperplanes $\mathcal A$, and $\mathcal M=M_W^{(D)}$, $N=N_W=(D-1)n$. A point of $V\otimes\R^D$ is a $D$-tuple $(v_1,\dots,v_D)$ of vectors of $V$, and it lies in $H\otimes\R^D$ exactly when all $v_j$ lie in $H$. We use Steinberg's theorem~\cite[Thm.~1.5]{Steinberg64}. The pointwise stabilizer $W_U$ of a subspace $U\subset V$ is the parabolic subgroup generated by the reflections in the hyperplanes that contain $U$. If $w\ne1$ fixes $(v_1,\dots,v_D)$, it fixes the span $U$ of the $v_j$, so $W_U\ne1$ contains a reflection whose hyperplane contains $U$, and the point is not in $\mathcal M$. Hence $W$ acts freely on $\mathcal M$.

\subsection{The model and the top cohomology}
De Concini and Salvetti, in Theorems~1.4.7 and~2.1.1 and Corollary~2.3.5 of~\cite{DS00}, building on Bj\"orner and Ziegler~\cite{BjornerZiegler92}, construct a finite free regular $W$-CW complex $X_W^{(D)}$ of dimension $N$ onto which $\mathcal M$ retracts $W$-equivariantly. Its cells correspond to pairs of an element of $W$ and a flag $\Gamma_1\supseteq\dots\supseteq\Gamma_{D-1}$ of subsets of $S$, and the dimension of a cell is $\sum_i\abs{\Gamma_i}$. There is one orbit of top cells, and one orbit of codimension-one cells for each $\sigma\in S$. By \ref{G:dim}, $g_W(D)\le N+1$.

Let $\chi=\det^{D-1}$, the orientation character of $V^{\oplus(D-1)}$, and let $\Z^\chi$ be the corresponding local system. Let $e_W\in H^N(\mathcal M/W;\Z^\chi)$ be the Euler class of the flat bundle $\mathcal M\times_WV^{\oplus(D-1)}$.

\begin{proposition}\label{prop:top}
$H^N(\mathcal M/W;\Z^\chi)$ is cyclic of order $d_W$, generated by $e_W$.
\end{proposition}

\begin{proof}
Since $\dim X_W^{(D)}=N$, the group is the cokernel of the coboundary from equivariant $(N-1)$-cochains to equivariant $N$-cochains with values in $\Z^\chi$. The second group is $\Z$, and the first is $\Z^S$. The incidence numbers of the top cell are computed in~\cite[Prop.~3.1.5]{DS00}. For $\sigma\in S$, the boundary of the top cell contains one cell of the orbit of $\sigma$ for each coset $\beta W_{S\setminus\sigma}$, with $\beta$ the minimal coset representative. Its incidence number is $(-1)^{(D-1)\ell(\beta)}$ times a sign that does not depend on $\beta$. With coefficients twisted by $\chi$ the factor $(-1)^{(D-1)\ell(\beta)}=\chi(\beta)$ cancels, so the coboundary of the generator of the orbit of $\sigma$ is $\pm[W:W_{S\setminus\sigma}]$ times the generator in degree $N$. The cokernel is therefore $\Z/d_W$.

The complex $X_W^{(D)}$ is dual to a stratification of $\mathcal M$~\cite[Thm.~1.4.7]{DS00}, and its top cells are dual to the strata $\{(v_1,0,\dots,0):v_1\in C\}$, one for each chamber $C$. The equivariant map $\mathcal M\to V^{\oplus(D-1)}$, $(v_1,\dots,v_D)\mapsto(v_2,\dots,v_D)$, gives a section of the bundle. Its zero set is the union of these strata, so it meets $X_W^{(D)}$ once in the interior of each top cell, transversally. An equivariant cochain is determined by its value on one top cell, so $e_W$ is represented by the cochain with value $\pm1$ there, which generates the cokernel.
\end{proof}

For $D=2$ this is the specialization to the sign representation of the computations of De Concini, Salvetti and Stumbo~\cite{DSS97,DS00}. For $W=\Sym_m$ it is due to Blagojevi\'c and Ziegler~\cite{BZ14}.

\subsection{Sylow subgroups and parabolic subgroups}

\begin{lemma}\label{lem:sylowpar}
For a prime $p$ and a Sylow $p$-subgroup $P$ of $W$, the following are equivalent.
\begin{enumerate}[label=\textup{(\alph*)}]
\item $p$ divides $d_W$.
\item No proper parabolic subgroup of $W$ contains $P$.
\item $V^P=0$.
\end{enumerate}
\end{lemma}

\begin{proof}
A parabolic subgroup $W_J$ contains a Sylow $p$-subgroup exactly when $p$ does not divide $[W:W_J]$, and every proper parabolic subgroup is conjugate to a subgroup of a maximal standard one. This gives the equivalence of (a) and (b). By Steinberg's theorem $P$ lies in the parabolic subgroup $W_{V^P}$, which is proper when $V^P\ne0$, and a proper parabolic subgroup fixes a non-zero vector. This gives the equivalence of (b) and (c).
\end{proof}

\begin{lemma}\label{lem:forget}
Let $Q\subset W$ be a subgroup. The genus of $\mathcal M\to \mathcal M/Q$ is at most $(D-1)\operatorname{codim}V^Q+1$.
\end{lemma}

\begin{proof}
Let $U=V^Q$, let $W'=W_U$, and let $\mathcal A'$ be the set of hyperplanes that contain $U$. Then $Q\subset W'$, and removing only the subspaces $H\otimes\R^D$ with $H\in\mathcal A'$ gives a larger space $\mathcal M'$ with a $W'$-equivariant inclusion $\mathcal M\subset \mathcal M'$. Since every $H\in\mathcal A'$ contains $U$, the space $\mathcal M'$ is the product of $M_{W'}^{(D)}$, formed for the essential action of $W'$ on $U^\perp$, with the contractible space $U\otimes\R^D$. It therefore has a free $W'$-model of dimension $(D-1)\operatorname{codim}U$. The covering $\mathcal M\to \mathcal M/Q$ is pulled back from this model, and \ref{G:dim} and \ref{G:pull} give the bound.
\end{proof}

\begin{lemma}\label{lem:embed}
Let $W_J$ be a parabolic subgroup with fixed space $U_J$, acting essentially on $V_J=U_J^\perp$. There is a $W_J$-equivariant embedding $M_{W_J}^{(D)}\to M_W^{(D)}$, where the left side is formed in $V_J$.
\end{lemma}

\begin{proof}
Choose $x_0\in U_J$ outside every hyperplane of $\mathcal A$ that does not contain $U_J$, and let $\delta>0$ be the least distance from $x_0$ to these hyperplanes. Send $u=(u_1,\dots,u_D)$ to $(x_0+\varepsilon u_1,\varepsilon u_2,\dots,\varepsilon u_D)$ with $\varepsilon=\delta/(2(1+\abs u))$. For a hyperplane containing $U_J$ the image avoids $H\otimes\R^D$ because $u$ does. For any other hyperplane the first coordinate lies within distance $\delta/2$ of $x_0$ and so off the hyperplane. The map is $W_J$-equivariant because $W_J$ fixes $x_0$ and preserves $\abs u$.
\end{proof}

\begin{proposition}\label{prop:sylowgenus}
For every prime $p$ and Sylow $p$-subgroup $P$, the genus of $\mathcal M\to \mathcal M/P$ equals $(D-1)\operatorname{codim}V^P+1$.
\end{proposition}

\begin{proof}
The upper bound is \cref{lem:forget}. If $P=1$ both sides equal $1$. Otherwise let $W'=W_{V^P}$, a parabolic subgroup that contains $P$ and acts essentially on $V'=(V^P)^\perp$, and put $N'=(D-1)\dim V'$. Since $P$ is a Sylow subgroup of $W'$ and fixes no non-zero vector of $V'$, \cref{lem:sylowpar} for $W'$ shows that $p$ divides $d_{W'}$. By \cref{prop:top} the Euler class $e_{W'}$ has order $d_{W'}$. The composite of restriction to $P$ and transfer is multiplication by $[W':P]$, which is prime to $p$, so the restriction of $e_{W'}$ to $M_{W'}^{(D)}/P$ is non-zero. It is the Euler class of a representation of $P$ and is pulled back from $BP$. By \ref{G:coh} the genus of $M_{W'}^{(D)}\to M_{W'}^{(D)}/P$ is at least $N'+1$. \Cref{lem:embed} and \ref{G:pull} carry this bound over to $\mathcal M$.
\end{proof}

\subsection{Proof of \texorpdfstring{\cref{thm:C}}{Theorem C}}
Part (i) follows from \cref{prop:sylowgenus}, from \ref{G:sub}, and from the model. If $d_W>1$, then $e_W\ne0$, and since it is pulled back from $BW$, \ref{G:coh} gives $g_W(D)\ge N+1$. If $d_W=1$, then every Sylow subgroup fixes a non-zero vector by \cref{lem:sylowpar}, so by \cref{prop:sylowgenus} and \ref{G:join} each Sylow subgroup $P$ admits a $P$-map from $X_W^{(D)}\subset \mathcal M$ to $P^{*N}\subset W^{*N}$. A group with $d_W=1$ has rank at least $3$, because rank-one groups have $d_W=2$, the dihedral group $I_2(k)$ has $d_W=k$, and $A_1\times A_1$ has $d_W=2$. So $N\ge3$, the join is $(N-2)$-connected with $N\le2(N-2)+1$, and \cref{thm:S} gives $g_W(D)\le N$. This proves (ii).

For (iv) put $L=(D-1)\max_pc_p+1$. If $d_W>1$, then $\max_pc_p=n$ and (iv) is (ii). Otherwise $n\ge3$, so the hypothesis gives $\max_pc_p\ge2$ and $L\ge3$. In the same way every Sylow subgroup $P$ admits a $P$-map from $X_W^{(D)}$ to the $(L-2)$-connected join $W^{*L}$, and the condition $N\le2(L-2)+1$ of \cref{thm:S} is equivalent to $(D-1)(2\max_pc_p-n)\ge1$, which is the hypothesis. This proves the formula. The fixed spaces of Sylow subgroups add over products, so $c_p$ is additive over the irreducible factors. For every irreducible type one has $2c_2\ge\operatorname{rank}$, with equality only for $I_2(k)$ with $k$ odd. Indeed, if $2$ divides $d_W$, then $c_2$ is the rank by \cref{lem:sylowpar}, and this covers $B_n$, $D_n$, $E_7$, $E_8$, $F_4$, $H_3$, $H_4$ and $I_2(k)$ with $k$ even. For $A_{m-1}$ one has $c_2=m-s_2(m)$, and $2s_2(m)\le m+1$ with equality only for $m=3$. For $E_6$ the parabolic subgroup of type $D_5$ has $d_{D_5}=2$, so its Sylow $2$-subgroup fixes no non-zero vector of a $5$-dimensional subspace and $c_2\ge5$. For $I_2(k)$ with $k$ odd the Sylow $2$-subgroup is generated by a reflection, so $c_2=1$. Hence $2\max_pc_p\ge n+1$ unless all factors are odd dihedral groups. For a product of $r$ odd dihedral groups, $c_2=r$ and $c_p=2\#\{i:p\mid k_i\}$ for odd $p$, which gives the stated exceptions.

Part (iii) follows from (ii) and the values of $d_W$ in \cref{tab:dW}. For $A_{m-1}$ the indices are the binomial coefficients $\binom mk$, whose greatest common divisor is $p$ if $m$ is a power of $p$ and $1$ otherwise. For $B_n$ the indices are $2^k\binom nk$, and for $D_n$ with $n\ge4$ they are $2^k\binom nk$ for $k\le n-2$ together with $2^{n-1}$. Since $\binom nk=\frac nk\binom{n-1}{k-1}$, the $2$-adic valuation of $2^k\binom nk$ is at least $k+v_2(n)-v_2(k)\ge1+v_2(n)$, with equality for $k=1$. Since $2^n$, and for $D_n$ also $2^{n-1}$, is one of the indices, $d$ is a power of $2$, and $n-1\ge1+v_2(n)$ for $n\ge4$. So $d_{B_n}=d_{D_n}=2^{1+v_2(n)}$. The exceptional groups follow from the orders of their parabolic subgroups. \qed

\begin{table}[ht]
\caption{The number $d_W$ for the irreducible finite reflection groups.}\label{tab:dW}
\centering
\small
\begin{tabular}{c|ccccccccc}
$W$ & $A_{m-1}$ & $B_n$, $D_n$ & $I_2(k)$ & $H_3$ & $H_4$ & $F_4$ & $E_6$ & $E_7$ & $E_8$\\
\hline
$d_W$ & $p$ if $m=p^k$, else $1$ & $2^{1+v_2(n)}$ & $k$ & $2$ & $120$ & $24$ & $9$ & $2$ & $240$
\end{tabular}
\end{table}

\begin{example}\label{ex:B}
For $W$ of type $B_n$ and $D=2$, the quotient $\mathcal M/W$ is the space of even monic polynomials $P(z)=Q(z^2)$ of degree $2n$ with $2n$ distinct roots, and a point of the covering is a labelling of the roots by $\pm1,\dots,\pm n$ compatible with $z\mapsto-z$. The genus is $n+1$, as De Concini and Salvetti showed~\cite[Thm.~4.2.1]{DS00}, so any algorithm that lists the roots of an even polynomial of degree $2n$ in this way needs at least $n$ branchings. For $D\ge3$ the genus is $(D-1)n+1$, by part (iii).
\end{example}

\section{Remarks}\label{sec:remarks}

\begin{remark}\label{rem:known}
In the plane, when some digit sum equals $2$, the formula gives $g(m,2)=m-1$. It agrees with the value $g(6,2)=5$ of~\cite{DPS04} and with the bounds of Roth~\cite{Roth08}.
\end{remark}

\begin{remark}\label{rem:growth}
Let $p_{\max}$ be the largest prime with $p_{\max}\le m$. By Bertrand's postulate $m$ has two digits in base $p_{\max}$, the first equal to $1$, so $m-s_{p_{\max}}(m)=p_{\max}-1$. Hence $g(m,D)\ge(D-1)(p_{\max}-1)+1$, and since the gaps between consecutive primes are $o(m)$, the genus is $(D-1)m+o(m)$ for fixed $D$. The maximum in $M(m)$ is often attained at a smaller prime. For $m=10$ the largest prime gives $6$, while $2$, $3$ and $5$ give $8$.
\end{remark}

\begin{remark}\label{rem:scope}
For $D=1$ the space $\Conf(\R,m)$ consists of $m!$ contractible components, which $\Sym_m$ permutes freely, so $g(m,1)=1$, which the formula also gives. The result concerns the genus only. It does not determine Smale's topological complexity of root-finding, for which the genus is a lower bound.
\end{remark}

\begin{remark}\label{rem:methods}
Restriction to Sylow subgroups combined with transfer is an old method in this area. \"Ozaydin~\cite{Ozaydin87} used it for the primary obstruction in the Tverberg problem, and Blagojevi\'c, L\"uck and Ziegler~\cite[Thms.~8.6--8.7]{BLZ15} for maps from configuration spaces to representation spheres. Chen and Wan~\cite[Lemma~6.3]{ChenWan25} prove a statement of this kind for the genus of a covering. In those problems the local maps come from fixed points of a $p$-subgroup on a sphere. Here the target is a join of copies of the group, which has no fixed points, and the local maps come from the forgetful map instead. Block decompositions by base-$p$ digits appear in the lower bounds of Vassiliev and Karasev, through an inclusion of a product of configuration spaces into $\Conf(\R^D,m)$. The proof above uses a map in the opposite direction, and the two directions together give the exact value.
\end{remark}

\appendix
\section{Frame averaging}\label{app:ml}

Frame averaging~\cite{PunyEtAl22} makes a network invariant under reordering the $n$ points of a cloud in $\R^d$ by averaging it over a small set of orderings that depends on the input. If the set must vary continuously, it has to carry weights. Dym, Lawrence and Siegel~\cite{DLS24} call a continuous, equivariant assignment of a probability measure $\mu_X$ on $\Sym_n$ to each cloud $X$ a robust frame, and its size is the largest support of $\mu_X$. They show that frames of size $1$, that is continuous canonical orderings, do not exist, and they construct frames whose size is linear in $n$ on clouds of distinct points. Let $\varphi(n,d)$ be the least size of a robust frame on clouds of $n$ distinct points in $\R^d$.

Let $P_k(\Sym_n)$ be the space of probability measures on $\Sym_n$ with support of size at most $k$, which is the $(k-1)$-skeleton of the simplex with vertex set $\Sym_n$. Unwinding the definitions of~\cite[Defs.~3.1, 3.5]{DLS24} shows that a robust frame of size at most $k$ is the same as a $\Sym_n$-map $\Conf(\R^d,n)\to P_k(\Sym_n)$. So $\varphi(n,d)-1$ is the analog sectional category of the covering $\Conf(\R^d,n)\to\Conf(\R^d,n)/\Sym_n$, in the sense of Knudsen and Weinberger~\cite[Def.~5.1]{KW24} and of Dranishnikov and Jauhari~\cite{DJ24}. The difference from the genus is that $\Sym_n$ does not act freely on $P_k(\Sym_n)$. The uniform measure on a subgroup of order at most $k$ is fixed by that subgroup.

\begin{proposition}\label{prop:frames}
Let $p_{\max}(n)$ be the largest prime $p\le n$. For all $n\ge2$ and $d\ge2$,
\[
p_{\max}(n)\ \le\ \varphi(n,d)\ \le\ g(n,d)
\]
The lower bound also holds for frames defined on all clouds, coincident points included.
\end{proposition}

\begin{proof}
The join $\Sym_n^{*k}$ maps equivariantly onto $P_k(\Sym_n)$ by sending a formal convex combination of permutations to the corresponding measure. This gives the upper bound, by \ref{G:join}. For the lower bound let $p=p_{\max}(n)$ and let $K\subset\Sym_n$ be generated by a $p$-cycle. A measure fixed by a non-trivial element of $K$ has support of size at least $p$, so for $k<p$ the group $K$ acts freely on $P_k(\Sym_n)$, which is then a free $K$-complex of dimension $k-1$. A frame of size $k<p$ would therefore give a $K$-map from $\Conf(\R^d,n)$, and hence from $\Conf(\R^d,p)$, which maps $K$-equivariantly into $\Conf(\R^d,n)$ by adding $n-p$ points far away on a line, to a free $K$-complex of dimension $k-1$, and the genus of $\Conf(\R^d,p)\to\Conf(\R^d,p)/K$ would be at most $k$. Karasev~\cite[Cor.~8]{Karasev09} shows that this genus is at least $(d-1)(p-1)+1\ge p$.
\end{proof}

In the plane the two bounds meet whenever the maximum in \cref{thm:A} is attained at the prime $p_{\max}(n)$, since that prime contributes exactly $p_{\max}(n)$ to the formula. Then $\varphi(n,2)=p_{\max}(n)$. This happens for $536$ of the $n\le1000$, among them $\varphi(15,2)=13$, $\varphi(18,2)=17$, $\varphi(21,2)=19$ and $\varphi(39,2)=37$. For prime $n$ this is immediate, for $n-1$ prime the digit sum of $n$ in base $n-1$ is $2$ and the primary obstruction suffices, and for the remaining $205$ values it needs \cref{thm:A}. A computer calculation of the equivariant obstruction on the Salvetti complex gives $\varphi(4,2)=4$. In higher dimensions the frame size and the genus separate. Knudsen and Weinberger~\cite[Thm.~1.2]{KW24b} bound the analog category of a finite group, which gives a bound on $\varphi(n,d)$ independent of $d$, while the genus grows linearly in $d$. Already $\varphi(2,d)=2$ for every $d$, while $g(2,d)=d$.

The upper bound $g(n,d)$ is proved by obstruction theory and gives no explicit frame. The dimension bound \ref{G:dim} can be realized by an explicit frame. For a cloud $X$ with coordinates $x^1,\dots,x^d$ and a scale $\varepsilon>0$, group the points into clusters by linking points whose first coordinates differ by at most $\varepsilon$, then split each cluster in the same way by the second coordinate, and so on up to coordinate $d-1$. Order the clusters by their coordinates and order the points inside each final cluster by the last coordinate. This gives an ordering $\sigma_\varepsilon(X)$ whenever the last coordinates inside each final cluster differ by more than $\varepsilon$, which holds for all $\varepsilon$ below a threshold $\varepsilon^*(X)>0$. Put
\[
\mu_X=\frac1{\varepsilon^*(X)}\int_0^{\varepsilon^*(X)}\delta_{\sigma_\varepsilon(X)}\,d\varepsilon
\]
For dissimilarities $\delta(i,j)$ between the points, the single-linkage distance of $i$ and $j$ is the least $t$ such that they are joined by a chain of points in which consecutive dissimilarities are at most $t$. Let $u_1$ be the single-linkage distance for $\abs{x^1_i-x^1_j}$, and for $\ell\ge2$ let $u_\ell$ be the single-linkage distance for $\max\bigl(u_{\ell-1}(i,j),\abs{x^\ell_i-x^\ell_j}\bigr)$. Two points lie in the same final cluster at scale $\varepsilon$ exactly when $u_{d-1}(i,j)\le\varepsilon$, and
\[
\varepsilon^*(X)=\min_{i<j}\max\bigl(u_{d-1}(i,j),\abs{x^d_i-x^d_j}\bigr)
\]
Single linkage is $1$-Lipschitz in the dissimilarities, so the $u_\ell$ and $\varepsilon^*$ are continuous, and $\varepsilon^*>0$ on clouds of distinct points. The ordering changes only at the finitely many values of the $u_\ell$, which depend continuously on $X$, so the weights of $\mu_X$ are continuous and $\mu_X$ is a robust frame. As $\varepsilon$ grows the clusters only merge, and the ordering changes only when the total number of clusters drops, so the support has at most $(d-1)(n-1)+1$ elements. For $n\ge3$ this is smaller than the size $d(n-1)$ of the construction in~\cite[Table~1]{DLS24}, and it is optimal for $d=2$ and $n$ prime by \cref{prop:frames}. We do not know an explicit frame of size $(d-1)(n-1)$ when $n$ is not a prime power, although \cref{thm:A} shows that one exists.

\subsection*{Use of AI tools}
The author used Claude (Anthropic) to check the wording of the text and to formalize in the proof assistant Lean~4 Legendre's formula and the fact that the indices of the Sylow subgroups of $\Sym_m$ have no common prime factor. The topological arguments have not been formalized yet, and their formalization is planned. The Lean code is available at \url{https://github.com/neria-baris/continuous-realization-lean}.

\bibliographystyle{amsplain}
\bibliography{references}

\end{document}